\documentclass{amsart}

\usepackage{amssymb,amsfonts,amscd}
\usepackage{mathtools}
\usepackage{enumitem}
\mathtoolsset{showonlyrefs}
\usepackage[colorlinks,linktocpage]{hyperref}
\hypersetup{linkcolor=[rgb]{0,0,0.715}}
\hypersetup{citecolor=[rgb]{0,0.715,0}}
\hypersetup{urlcolor=magenta}

\newtheorem{thm}{Theorem}[section]

\newtheorem{lem}[thm]{Lemma}

\theoremstyle{definition}

\theoremstyle{remark}

\numberwithin{equation}{section}

\title[Positive Ricci and non proper Busemann on $\mathbb{R}^3$]{An explicit metric on $\mathbb{R}^3$ with positive Ricci curvature and non-proper Busemann functions}
\author[Ruochen Xue]{Ruochen Xue}
\address[]{Department of Mathematics, University of California,  Santa Barbara, CA, USA.}
\email{ruochenxue@ucsb.edu}
\begin{document}
	
	\begin{abstract}
	    We  construct an explicit metric on $\mathbb{R}^3$ with positive Ricci curvature and non proper Busemann function at every point. This gives a negative answer to the last remaining dimension of the long time open problem of whether the Busemann function at a point of an open nonnegative Ricci curved manifold is proper. 
	\end{abstract}

    
	\maketitle

\tableofcontents

\section{Introduction}

A ray in a complete Riemannian manifold is a unit-speed geodesic $\gamma:[0,\infty)\to M$ satisfying $d(\gamma(t),\gamma(s))=|t-s|$ for any $t,s\geq0$, the Busemann function associated with a ray $\gamma$ is defined as
$$b_\gamma(x)=\lim\limits_{t\to+\infty} t-d(x,\gamma(t)).$$ 
The Busemann function at a point $p\in M$ is defined as $b_p(x)=\sup_{\gamma} b_\gamma(x)$, where $\sup$ is taken over all rays starting at $p$. Busemann functions turn out to be important in the study of Riemannian geometry. For example, the Busemann function associated with a ray is used to prove the celebrated Cheeger-Gromoll splitting theorem, see \cite{CGsplit,EH84} and \cite[section7.3]{Petersen}; the Busemann function at a point is used to prove the celebrated Cheeger-Gromoll Soul theorem, see \cite{CGsoul} and \cite[Section 12.4]{Petersen}; it was also discussed by Yau in \cite[Section 2.2.1]{Yau}. In fact, in the proof of the Cheeger-Gromoll soul theorem, it can be shown that under the assumption of  nonnegative sectional curvature, the Busemann function at a point $b_p$ is proper and convex for any point $p\in M$. It has been an open question for a long time whether the Busemann function $b_p$ is always proper for manifolds with nonnegative Ricci curvature. Here we say that a function $f:M\to\mathbb{R}$ is proper if $f^{-1}(A)$ is compact in $M$ for any compact set $A$ of $\mathbb{R}$. Under further assumptions of Euclidean volume growth \cite{Shen96} and linear volume growth \cite{Sor98}, the properness of Busemann function at a point with nonnegative Ricci curvature is proved to be true.  For some properties and applications of Busemann functions, we refer to \cite{CGsplit,CGsoul,Wu79,EH84,Shiohama1984,Shen93,Shen96,Sor98,Sor00a,Sor00b,Zhu25,Ye26,NT03,LW04}.

There is another notion of the Busemann function at a point in some literatures, for example, \cite{Wu79,Shen93} uses  
$$\hat{b}_p(x)=\lim\limits_{t\to\infty} t-d(x,S_t(p)),$$
where $S_t(p)$ is the geodesic sphere of radius $t$ at $p$. Following \cite{PW_busemann}, this function $\hat{b}_p$ is called the \textit{spherical Busemann function} at $p$ in this paper. It follows from the definition that $b_p\le \hat{b}_p$ (see \cite[Section 2.1]{Shen93}), so properness of $b_p$ implies properness of $\hat{b}_p$. The properness of $\hat{b}_p$ does not rely on the point $p\in M$ \cite[Lemma 3]{Shen93}.

In \cite[Theorem A]{PW_busemann}, Pan and Wei constructed examples of open manifolds with positive Ricci curvature and non-proper spherical Busemann function for any dimension $n\geq4$, consequently, the corresponding Busemann function is also non-proper. 

In dimension 3, on the other hand, nonnegative Ricci curved manifolds shared many similar properties with nonnegative sectional curved manifolds. For example, any 3-dimensional manifold with nonnegative Ricci curvature also admits a metric with nonnegative sectional curvature \cite{Liu_3_dim_Ricci} and thus the Milnor conjecture of finite generation of fundamental group is true in dimension 3 \cite{Liu_3_dim_Ricci,Pan_Milnor_dim_3}.  It is interesting and natural to ask whether the Busemann function is proper in dimension $n=3$ with nonnegative Ricci curvature, see \cite[Question 3.2] {Wei_note} and \cite[Question 11]{PW_Survey}. 

In this paper, we give a negative answer to this question in dimension 3 by constructing an explicit metric on $\mathbb{R}^3$ with positive Ricci curvature and non-proper spherical Busemann function at every point:

\begin{thm} \label{main_thm}
There is a smooth complete metric with strictly positive Ricci curvature in $M=\mathbb {R}^3$ with a nonproper spherical Busemann function at every point. In fact, in this metric, $b_p=\widehat b_p$ for any $p\in M$.
\end{thm} 

Note that in the construction of \cite{PW_busemann}, they consider a doubly warped product metric  $g=dr^2+f(r)^2ds_{k-1}^2+h(r)^2 ds_1^2$ on $[0,\infty)\times S^{k-1}\times S^1$ and use the fundamental group action to lift that metric into universal cover. Their method cannot be adapted to dimension 3 because, if we consider this metric $dr^2+h^2dz^2+f^2d\theta$ in $\mathbb{R}^3$ with nonnegative Ricci curvature, where the warping functions $f$ and $h$ only depend on $r$, it is not hard to see this metric in fact has nonnegative sectional curvature and thus it's Busemann function is proper at every point. So in our construction, we need the warping functions $f$ and $h$ to depend both on $r$ and $z$. 

The idea of proving Theorem \ref{main_thm} is to perturb a metric $g_0 = dr^2+dz^2+f_0^2d\theta^2$ on $\mathbb{R}^3$ with nonnegative Ricci curvature a little bit to a positive Ricci curved metric $g=dr^2+h(r,z)^2dz^2+f(r,z)^2d\theta^2$, while after the perturbation, the function $h$ satisfies some conditions  which can guarantee no non-radial rays by the second variation formula, and thus the Busemann function at every point is non-proper. The choice of $f_0$ and the requirements for non-properness fits each other, so it is feasible to choose warping functions $h$ and $f$ that satisfy all requirements. %Notice that here the warping functions $h,f$ depend on both $r$ and $z$, which makes the computation a little bit complicated but we still can design those functions.

This paper is organized as follows: In section \ref{formulas} we list all formulas for geodesic equation and Ricci curvature that we may need. In section \ref{criterion1} we give a criterion to guarantee non proper Busemann function and use that criterion to prove  non-properness using the ideas of projecting to a 2-dimensional quotient space and applying the second variation formula to rule out non-radial rays. In section \ref{criterion2} we give the explicit function $f_0$ and the criterion for positive Ricci curvature. Finally, in section \ref{metric} we construct the explicit functions $h$ and $f$, we first give basic ideas to construct those functions in sections \ref{h} and \ref{f}, then verify this construction satisfies our requirement in section \ref{explicit}. %Section \ref{metric} is long in some sense because the construction is delicate thus the author want to explain the basic idea before the construction. 

\textbf{Acknowledgments.} The author is grateful to his PhD advisor Professor Guofang Wei for suggesting this problem and for many insightful guidance and discussions throughout this work. He also thanks Professor Xiaochun Rong for his continuous encouragement and Professor Jiayin Pan, his friends Yusen Xia and Jia-lin Hsu for many fruitful discussions.

\textbf{AI disclosure statement.} The author comes with the idea of considering metrics in the forms of \eqref{R^3 metric} and using the second variation formula to exclude non-radial rays. The author also observes that it gives us flexibility to construct the functions $f$ and $g$ by requiring the slow curvature decay in condition \ref{iv} of section \ref{nonproper_conditions}. Chat GPT 6.2 is used to construct the explicit functions $f$ and $g$ according to some rough ideas of the author. More importantly, Chat GPT 6.2 is used to prove inequalities in section \ref{explicit}. The author tries his best to make the constructions as simple as possible and to make this paper as readable as possible. All AI-assisted suggestions were independently checked, developed, and verified by the author, who takes full responsibility for the content of the paper.

\section{Preliminaries}\label{formulas}
In this section we list the curvature and geodesic formulas for the warped product metric which we will use.

We use the cylindrical coordinate $(r,z,\theta)$ in $M=\mathbb{R}^3$ and consider the metric
\begin{equation}\label{R^3 metric}
 g=dr^2+h(r,z)^2dz^2+f(r,z)^2d\theta^2. \quad r\in[0,\infty), z\in\mathbb{R},\theta\in\mathbb{S}^1
\end{equation}

Let $N$ be the quotient space of $M$ by the action of $\theta\in\mathbb{S}^1$. Then $N$ is homeomorphic to the half plane $[0,\infty)\times\mathbb{R}$ with the metric $g_N=dr^2+h(r,z)^2dz^2$. By simple calculations, the geodesic equations of $M$ are
\begin{equation}\label{geodesic_R^3}
\begin{cases}
    \displaystyle
    \ddot r=hh_r\dot z^2+ff_r\dot\theta^2,\\[6pt]
    \displaystyle
    \ddot z=-2\frac{h_r}{h}\dot r\dot z
    -\frac{h_z}{h}\dot z^2
    +\frac{ff_z}{h^2}\dot\theta^2,\\[6pt]
    \displaystyle
    \ddot\theta=-2\frac{f_r}{f}\dot r\dot\theta
    -2\frac{f_z}{f}\dot z\dot\theta,\\[6pt]
    \displaystyle
    \dot r^2+h^2\dot z^2+f^2\dot\theta^2=1.
\end{cases}
\end{equation}
whereas the geodesic equations of $N$ are
\begin{equation}\label{geodesic_N}
\begin{cases}
    \displaystyle
    \ddot r=hh_r\dot z^2,\\[6pt]
    \displaystyle
    \ddot z=-2\frac{h_r}{h}\dot r\dot z
    -\frac{h_z}{h}\dot z^2,\\[6pt]
    \displaystyle
    \dot r^2+h^2\dot z^2=1.
\end{cases}
\end{equation}

The Gaussian curvature of $N$ is
\begin{equation}\label{curvature_N}
    K_N=-\frac{h_{rr}}{h}.
\end{equation} 

Under the orthogonal basis $\{e_1=\partial_r, e_2=h^{-1}\partial_z, e_3 =f^{-1}\partial_\theta\}$. The Ricci curvature of $M$ can be computed as 
\begin{equation}
\begin{cases}
    \displaystyle
    \left.\operatorname{Ric}_g\right|_{TN}
    =K_Ng_N-\frac{1}{f}\operatorname{Hess}_N f,\\[6pt]
    \displaystyle
    \operatorname{Ric}_g(e_3,e_3)
    =-\frac{\Delta_N f}{f}.
\end{cases}
\end{equation}

If we write the matrix of Ricci curvature tensor with respect to the orthogonal basic $\{e_1,e_2,e_3\}$, we have
\begin{equation}\label{Ricci_matrix}
    \operatorname{Ric}
    =
    \begin{pmatrix}
        \operatorname{Ric}_{11}
        &\operatorname{Ric}_{12}&0\\
        \operatorname{Ric}_{12}
        &\operatorname{Ric}_{22}&0\\
        0&0&\operatorname{Ric}_{33}
    \end{pmatrix}.
\end{equation}
where
\begin{equation}\label{Ricci_components}
\begin{aligned}
    \operatorname{Ric}_{11}
    &=-\frac{h_{rr}}{h}-\frac{f_{rr}}{f},\\[4pt]
    \operatorname{Ric}_{22}
    &=-\frac{h_{rr}}{h}
      -\frac{h_rf_r}{hf}
      -\frac{f_{zz}}{h^2f}
      +\frac{h_zf_z}{h^3f},\\[4pt]
    \operatorname{Ric}_{12}
    &=-\frac{f_{rz}}{hf}
      +\frac{h_rf_z}{h^2f},\\[4pt]
    \operatorname{Ric}_{33}
    &=-\frac{f_{rr}}{f}
      -\frac{h_rf_r}{hf}
      -\frac{f_{zz}}{h^2f}
      +\frac{h_zf_z}{h^3f}.
\end{aligned}
\end{equation}
In particular,
\begin{equation}\label{Ricci_relation}
    \operatorname{Ric}_{33}
    =\operatorname{Ric}_{11}
     +\operatorname{Ric}_{22}
     -2K_N.    
\end{equation}

\section{A criterion for nonproper Busemanns function}\label{criterion1}
In this section, under the metric expression in \eqref{R^3 metric}, we give a criterion to guarantee nonproper Busemann functions. We borrow some ideas from \cite{PW_busemann}, for example, the requirement of $h_r<0$, projection into 2-dimension quotient space in Lemma \ref{ray_M}, and exclude non-radial rays in Lemma \ref{ray_N}. But our methods of realizing them are different from \cite{PW_busemann}. 

\subsection{The criterion} \label{nonproper_conditions}
We require the following four conditions on the
warping functions $h$ and $f$.

\begin{enumerate} [label=(\roman*)]
    \item\label{i} \textbf{Smoothness and growth control.}
    The functions $h$ and $f/r$ are smooth functions
    of $(r^2,z)$ and satisfy
    \[
        h(0,z)=1,\qquad
        \left.\frac{f}{r}\right|_{r=0}=1.
    \]
    Moreover,
    \[
        \frac12\leq h\leq 1,\qquad
        0<f^2\leq r
    \]
    for all $r>0$ and $z\in\mathbb{R}$.

    \item\label{ii} \textbf{Radial monotonicity.}
    For all $r>0$ and $z\in\mathbb{R}$,
    \[
        h_r(r,z)<0.
    \]

    \item\label{iii} \textbf{Uniform radial derivative bound in conical regions.}
    For every $0<m<M<\infty$, there exist constants
    $R>0$ and $c>0$ such that
    \[
        \inf_{\substack{r\geq R\\
                        mr\leq |z|\leq Mr}}
        \bigl(-rh_r(r,z)\bigr)\geq c.
    \]

    \item\label{iv} \textbf{Slow curvature decay near the axis.}
    Along every sequence $(r_j,z_j)\in N$ satisfying
    \[
        |z_j|\longrightarrow\infty,
        \qquad
        \frac{r_j}{|z_j|}\longrightarrow 0,
    \]
    the Gaussian curvature of $(N,g_N)$ satisfies
    \[
        z_j^2 K_N(r_j,z_j)\longrightarrow+\infty,
        \qquad
        K_N=-\frac{h_{rr}}{h}.
    \]
\end{enumerate}

\subsection{Smoothness and completeness of extended metrics}
By condition \ref{i} in section \ref{nonproper_conditions}, the metric can be rewritten as
\begin{align*}
    g
    &=dr^2+f^2d\theta^2+h^2dz^2\\
    &=\frac{f^2}{r^2}g_{\mathbb{R}^2}
      +\left(1-\frac{f^2}{r^2}\right)dr^2
      +h^2dz^2\\
    &=\frac{f^2}{r^2}g_{\mathbb{R}^2}
      +\frac{1-f^2/r^2}{4r^2}d(r^2)^2
      +h^2dz^2,
\end{align*}

where $g_{\mathbb{R}^2}=dr^2+r^2d\theta^2$ is the Euclidean metric in $\mathbb{R}^2$. Since $r^2$ is smooth in $\mathbb{R}^2$ and $f^2/r^2$ is a smooth function of $(r^2,z)$ with value $1$ at $r=0$ by our requirement, the coefficient $(1-f^2/r^2)/r^2$ extends smoothly across the axis. Hence $g$ extends smoothly to a metric in $M=\mathbb{R}^3$. Along the axis, $d(r^2)=0$ and $f^2/r^2=h=1$, so the extended metric agrees with the Euclidean metric there and is therefore positive definite.
Similarly, the metric $g_N=dr^2+h^2dz^2$ on $N=[0,\infty)\times\mathbb{R}$ can be extended to a smooth metric on doubled plane $\mathbb{R}^2$.

We remark that in condition \ref{i} of section \ref{nonproper_conditions} we require that $h\geq 1/2$, so the extended metric is complete. In fact, $h\geq 1/2$ means that the length of any piecewise smooth curve
$\gamma(t)=(r(t),z(t),\theta(t))$ joining $p$ to $q$
satisfies
\[
\begin{aligned}
    L_g(\gamma)
    &=\int\sqrt{\dot r^2+h^2\dot z^2
                   +f^2\dot\theta^2}\,dt\\
    &\geq\int|\dot r|\,dt
    \geq |r(p)-r(q)|
\end{aligned}
\]
and
\[
    L_g(\gamma)
    \geq\int h|\dot z|\,dt
    \geq\frac12\int|\dot z|\,dt
    \geq\frac12|z(p)-z(q)|.
\]
Taking the infimum over all such curves gives
\begin{equation}\label{distance_lower_bound_M}
    d_g(p,q)\geq
    \max\left\{
        |r(p)-r(q)|,\,
        \frac12|z(p)-z(q)|
    \right\}.
\end{equation}
Consequently, in Cartesian coordinates $(x,y,z)$,
where $r^2=x^2+y^2$, we have
\[
    \overline{B}_g(p,R)
    \subset
    \left\{
        (x,y,z)\in\mathbb{R}^3:
        \begin{aligned}
            x^2+y^2&\leq (r(p)+R)^2,\\
            |z-z(p)|&\leq 2R
        \end{aligned}
    \right\}.
\]
The set on the right-hand side is compact, by the Hopf--Rinow theorem,
$(M,g)$ is complete. Similarly, the metric $(N,g_N)$ is complete and 
\begin{equation}\label{distance_lower_bound_N}
    d_{g_N}(p,q)\geq
    \max\left\{
        |r(p)-r(q)|,\,
        \frac12|z(p)-z(q)|
    \right\}.
\end{equation}

\subsection{Ray rigidity}

We call a ray $\gamma$ at $p=(r_0,z_0)\in N$ is \textit{radial} if $\gamma(t)=(r_0+t,z_0)$. Similarly, a ray $\gamma$ at $p=(r_0,\theta_0,z_0)\in M$ is \textit{radial} if $\gamma(t)=( r_0+t,\theta_0,z_0)$. In this section, we prove that all rays in $M$ must be radial.

First, we use the second variation formula to prove that  all rays in $N$ must be radial. 

\begin{lem}\label{ray_N}
All rays in the half-plane $N$ must be radial
\end{lem}

Before the proof, we first review the formulas in section \ref{formulas} that we need.
In $(N,g_N)$, the geodesic equation gives

\begin{equation}\label{N1}
    \ddot r=hh_r\dot z^2,
\end{equation}

\begin{equation}\label{N3}
\dot r^2+h^2\dot z^2=1,
\end{equation}

\begin{proof}[Proof of Lemma \ref{ray_N}]
Because $h$ can be evenly extended to a metric on the doubled plane $\widetilde{N}=\mathbb{R}^2$ and the reflection along $z$-axis is an isometry, we can assume that for any two points $p,q\in N$, the minimal geodesic $\gamma$ connecting them in $\widetilde{N}$ is contained in $N$. Furthermore, by the uniqueness of solution to geodesic equations, we can assume that either a geodesic $\gamma(t)=(r(t),z(t)$ is along the $z$-axis (which means $\gamma(t)=(0,z_0\pm t)$ and lies in the region of condition \ref{iv} in section \ref{nonproper_conditions}) or $r(t)>0$ for any $t>0$. Notice that in our construction,  
\[
    h(0,z)=1,\qquad
    h_r(0,z)=0,\qquad
    h_z(0,z)=0.
\]
so the $z$-axis $\gamma(t)=(0, z_0\pm t)$ satisfies the geodesic equations. 

Since the radial equation $\gamma_0(t)=(t+t_0,z_0)$ satisfy the geodesic equations, for any geodesic $\gamma(t)$, if there exists a time $t$ such that $\dot z(t)=0$, then $\gamma$ must be radial. So in order to exclude non-radial rays, we can assume $\dot z(t)\neq 0$ for any $t\in [0,
\infty)$. By condition \ref{ii} of section \ref{nonproper_conditions} and \eqref{N1} we have 
\[
    \ddot r=hh_r\dot z^2<0.
\]
This forces $\dot r>0$ because $r>0$. Fix $t_0>0$. Since $\dot z(t_0)\neq 0$, the unit-speed condition gives
$\dot r(t_0)<1$. Thus, for every $t\geq t_0$,
\[
    0<\dot r(t)<\dot r(t_0)<1.
\]
By \eqref{N3} and $1/2\leq h\leq 1$ in condition \ref{i} of section \ref{nonproper_conditions}  , we obtain
\[
    0<\sqrt{1-\dot r(t_0)^2}
    \leq|\dot z(t)|\leq 2.
\]
Since $\dot z$ has a fixed sign, integration yields constants $c_1,c_2>0$ such that
\begin{equation}
    c_1t\leq |z(t)|\leq c_2t
    \label{linear_height_growth}
\end{equation}
for all sufficiently large $t$. Since $\dot r$ is decreasing and nonnegative, the limit
\[
    \alpha:=\lim_{t\to\infty}\dot r(t)\geq 0
\]
exists. Moreover,
\[
    \lim_{t\to\infty}\frac{r(t)}{t}=\alpha.
\]
We claim that $\alpha=0$. Suppose otherwise. Then, for sufficiently large $t$,
\[
    \frac{\alpha}{2}t
    \leq r(t)\leq 2\alpha t.
\]
Together with \eqref{linear_height_growth}, this implies
\[
    \frac{c_1}{2\alpha}r(t)
    \leq |z(t)|
    \leq \frac{2c_2}{\alpha}r(t).
\]
Hence the tail of $\gamma$ lies in a conical region
to which condition \ref{iii} of section \ref{nonproper_conditions} applies. There exists $c>0$ such that
\[
    -h_r(r(t),z(t))\geq\frac{c}{r(t)}
\]
for all sufficiently large $t$. Using $h\geq 1/2$, the positive lower bound for $|\dot z|$, and $r(t)\leq 2\alpha t$, we obtain
\[
    -\ddot r
    =h(-h_r)\dot z^2
    \geq\frac{c'}{r(t)}
    \geq\frac{c''}{t}
\]
for some constants $c',c''>0$. Integrating from a sufficiently large fixed time $T_0$ to $t$ gives
\[
    \dot r(t)
    \leq\dot r(T_0)
        -c''\log\frac{t}{T_0}
    \longrightarrow-\infty,
\]
contradicting $\dot r(t)\geq 0$. Therefore $\alpha=0$, and we have proved
\begin{equation}
    r(t)=o(t),\qquad |z(t)|\asymp t.
    \label{ray_asymptotics}
\end{equation}
In particular,
\[
    |z(t)|\longrightarrow\infty,\qquad
    \frac{r(t)}{|z(t)|}\longrightarrow 0.
\]
Thus we proved that every non-radial geodesic will eventually enter the region near $z$-axis in condition \ref{iv} of section \ref{nonproper_conditions} . Next, we will use second variation formula to exclude rays in this region.

Let $\gamma$ be a geodesic in $N$, For sufficiently large $T$, we consider the index form in the segment $\gamma|_{[T,2T]}$ for every smooth normal vector field $V$
vanishing at the endpoints:
\begin{equation}
    I(V,V)
    =
    \int_T^{2T}
    \left(
        |D_tV|^2-K_N(\gamma(t))|V|^2
    \right)\,dt
    \geq 0.
    \label{index_form}
\end{equation}
Let $\nu(t)$ be a parallel unit normal vector
field along $\gamma$, and choose a fixed nonzero
function $\eta\in C_c^\infty((1,2))$.
Define
\[
    V_T(t)=\eta(t/T)\nu(t).
\]
Since $D_t\nu=0$, we have
\[
    D_tV_T=\frac1T\eta'(t/T)\nu(t).
\]
Substituting into \eqref{index_form} and
changing variables $\tau=t/T$, we obtain
\begin{align*}
    I(V_T,V_T)
    &=
    \frac1T\int_1^2|\eta'(\tau)|^2\,d\tau\\
    &\quad
    -T\int_1^2 K_N(\gamma(T\tau))
                 \eta(\tau)^2\,d\tau\\
    &\leq
    \frac1T
    \left[
        \int_1^2|\eta'(\tau)|^2\,d\tau
        -
        \left(
            \inf_{T\leq t\leq 2T}
            t^2K_N(\gamma(t))
        \right)
        \int_1^2\frac{\eta(\tau)^2}{\tau^2}\,d\tau
    \right].
\end{align*}
By condition \ref{iv} of section \ref{nonproper_conditions},
\[
    \inf_{T\leq t\leq 2T}
    t^2K_N(\gamma(t))
    \longrightarrow+\infty.
\]
Thus $I(V_T,V_T)<0$ for sufficiently large $T$, this means $\gamma|_{[T,2T]}$ is no longer minimal for $T$ large enough. This excludes rays of non-constant $z$ coordinate in $N$.
\end{proof}

Next we can also prove that any ray in $M$ must also be radial.
\begin{lem}\label{ray_M}
All rays in the 3-dimensional manifolds $M=\mathbb{R}^3$ must be radial
\end{lem}

\begin{proof}
Let $\pi:M\to N, \quad (r,z,\theta)\mapsto(r,z)$ denote the projection map. Since projection does not increase the length of curves, we have
\[
    d_N(\pi(p),\pi(q))\leq d_g(p,q)
\]
for every $p,q\in M$.

We first establish a distance comparison between $M$ and its quotient $N$.
Fix
\[
    p=(r_p,z_p,\theta_p),\qquad
    q=(r_q,z_q,\theta_q),
\]
and set
\[
    L=d_N(\pi(p),\pi(q))>0.
\]
Let $\sigma(s)=(r(s),z(s))$, $s\in[0,L]$, be a unit-speed minimizing curve in $N$ connecting $\pi(p)$ to $\pi(q)$. Then $\dot r^2+h^2\dot z^2=1$ and in particular, $|\dot r|\leq 1$, and hence
\begin{equation}
    r(s)\leq r_p+s.\label{r_comparison}
\end{equation}
Denote the angular difference by $\Delta\theta=\theta_q-\theta_p$ such that $|\Delta\theta|\leq\pi$. Define a lift of $\sigma$ to $M$ by
\[
    \widetilde{\sigma}(s)
    =(r(s),z(s),\theta(s)),
\]
where
\[
    \theta(s)=\theta_p+
    \Delta\theta\frac{\log(1+s)}{\log(1+L)}.
\]
Then
\[
    \theta(0)=\theta_p,\qquad
    \theta(L)=\theta_q,\qquad
     \dot\theta(s)
    =\frac{\Delta\theta}{(1+s)\log(1+L)}.
\]

By condition \ref{i} in section \ref{nonproper_conditions} and \eqref{r_comparison}, we have
\[
    f^2\leq r(s)\leq r_p+s
    \leq(1+r_p)(1+s).
\]
Using the inequality
$\sqrt{1+x}\leq 1+x/2$ for $x\geq 0$, we obtain
\begin{align*}
    d_g(p,q)
    &\leq L_g(\widetilde{\sigma})\\
    &=\int_0^L
      \sqrt{\dot r^2+h^2\dot z^2
      +f^2\dot\theta^2}\,ds\\
    &=\int_0^L\sqrt{1+f^2\dot\theta^2}\,ds\\
    &\leq L+\frac12\int_0^L
                   f^2\dot\theta^2\,ds\\
    &\leq L+
      \frac{(1+r_p)(\Delta\theta)^2}
           {2\log^2(1+L)}
      \int_0^L\frac{ds}{1+s}\\
    &\leq L+
      \frac{(1+r_p)\pi^2}{2\log(1+L)}.
\end{align*}
Consequently,
\begin{equation}
\label{quotient_distance_comparison}
    0\leq d_g(p,q)-d_N(\pi(p),\pi(q))
    \leq\frac{(1+r_p)\pi^2}{2\log(1+L)}.
\end{equation}
In particular, for fixed $p$, the difference between the two distances tends to zero as $L\to\infty$.

Now let $\gamma:[0,\infty)\to M$ be a ray starting from $p$, and write
\[
    \bar\gamma=\pi\circ\gamma,\qquad
    L_t=d_N(\bar\gamma(0),\bar\gamma(t)).
\]
\eqref{distance_lower_bound_N} implies $L_t\to\infty$.
Hence \eqref{quotient_distance_comparison}
gives
\begin{equation}
\label{distance_deficit}
    0\leq t-L_t
    \leq\frac{(1+r_p)\pi^2}{2\log(1+L_t)}
    \longrightarrow 0.
\end{equation}

We claim that $\bar\gamma$ is a ray in $N$. Indeed, fix $0\leq a<b$. Since $\pi$ is $1$-Lipschitz, for every $t>b$ we have
\begin{align*}
    L_t
    &\leq d_N(\bar\gamma(0),\bar\gamma(a))
       +d_N(\bar\gamma(a),\bar\gamma(b))
       +d_N(\bar\gamma(b),\bar\gamma(t))\\
    &\leq a+d_N(\bar\gamma(a),\bar\gamma(b))
       +t-b.
\end{align*}
Therefore,
\[
    0\leq b-a-d_N(\bar\gamma(a),\bar\gamma(b))
    \leq t-L_t.
\]
Letting $t\to\infty$ and using \eqref{distance_deficit}, we obtain
\[
    d_N(\bar\gamma(a),\bar\gamma(b))=b-a.
\]
Thus $\bar\gamma$ is a unit-speed ray in $N$.

By Lemma \ref{ray_N}, we have
\[
    \bar\gamma(t)=(r_0+t,z_0).
\]
In particular, $\dot r=1$ and $\dot z=0$. Thus
\[
    1=\dot r^2+h^2\dot z^2+f^2\dot\theta^2
     =1+f^2\dot\theta^2.
\]
which implies $\dot\theta=0$. Consequently,
\[
    \gamma(t)=(r_0+t,z_0,\theta_0).
\]
\end{proof}

\subsection{The Busemann function}

We now compute the Busemann functions using the classification of rays and the distance comparison established above.

\begin{thm}
\label{busemann_nonproper}
Under conditions \ref{i}, \ref{ii}, \ref{iii}, \ref{iv} in section \ref{nonproper_conditions}, for every $p\in M$ we have
\[
    b_p(x)=r(x)-r(p),
\]
and in particular, the Busemann function at any point $p\in M$ is nonproper.
\end{thm}

\begin{proof}
By Lemma \ref{ray_M}, every ray starting from $p$ has the form
\[
    \gamma(t)=(r(p)+t,z(p),\theta_0).
\]
Fix $x\in M$. Since $r$ is $1$-Lipschitz, for sufficiently large $t$ we have
\[
    d_N(\pi(x),\pi(\gamma(t)))
    \geq t+r(p)-r(x).
\]
On the other hand, since in condition \ref{i} of section \ref{nonproper_conditions} we have $h\leq 1$, $g_N=dr^2+h^2dz^2\leq dr^2+dz^2.$
Using the Euclidean straight segment connecting $\pi(x)$ and $\pi(\gamma(t))$ as a competitor, we obtain
\begin{align*}
    d_N(\pi(x),\pi(\gamma(t)))
    &\leq
    \sqrt{(t+r(p)-r(x))^2+(z(p)-z(x))^2}\\
    &\leq t+r(p)-r(x)
    +\frac{(z(p)-z(x))^2}
    {2(t+r(p)-r(x))}.
\end{align*}
The second term tends to $0$ when $t$ tends to $+\infty$. Consequently,
\[
    d_N(\pi(x),\pi(\gamma(t)))
    =t+r(p)-r(x)+o(1).
\]

By the distance comparison
\eqref{quotient_distance_comparison},
\[
    d_g(x,\gamma(t))
    -d_N(\pi(x),\pi(\gamma(t)))=o(1).
\]
It follows that
\[
    d_g(x,\gamma(t))
    =t+r(p)-r(x)+o(1).
\]
Therefore,
\begin{equation}
\label{ray_busemann}
    b_\gamma(x)
    :=\lim_{t\to\infty}
    \bigl(t-d_g(x,\gamma(t))\bigr)
    =r(x)-r(p).
\end{equation}
Since the right-hand side is independent of the choice of $\gamma$, we also have
\[
    b_p(x)
    :=\sup_{\gamma(0)=p}b_\gamma(x)
    =r(x)-r(p),
\]
where the supremum is taken over all rays starting from $p$. Thus the 0-level set of Busemann function at $p$ is 
\[
    b_p^{-1}(0)={x\in M:r(x)=r(p)}
\]
Which is noncompact and thus the Busemann function in nonproper.
\end{proof}

\subsection{The spherical Busemann function}
We next prove a stronger assertion that under our conditions, the spherical Busemann function is equal to the Busemann function at every point, so it is again nonproper.

\begin{thm}\label{spherical}
Under conditions \ref{i}, \ref{ii}, \ref{iii}, \ref{iv} in section \ref{nonproper_conditions},for every $p\in M$ we have 
\[    
\hat{b}_p(x)=b_p(x)=r(x)-r(p).
\]
\end{thm}

Before proving the theorem \ref{spherical}, we establish the following:

\begin{lem}
For every sequence $q_j$ that escapes all compact subsets of $M$, we have
\begin{equation}
\label{normalized_distance_limit}
    d_g(x,q_j)-d_g(p,q_j)
    \longrightarrow r(p)-r(x).
\end{equation}

\end{lem}
\begin{proof}
Let $\gamma_j$ be a unit-speed minimizing geodesic from $p$ to $q_j$. Since $M$ is complete and $q_j$ escapes all compact sets, we have
\[
    d_g(p,q_j)\longrightarrow\infty.
\]
By compactness of the unit tangent sphere at $p$, after passing to a subsequence, the geodesics $\gamma_j$ converge locally uniformly to a ray $\gamma$ starting from $p$.

For every fixed $t>0$ and all sufficiently large $j$, the triangle inequality gives
\begin{align*}
    d_g(x,q_j)
    &\leq d_g(x,\gamma_j(t))
         +d_g(\gamma_j(t),q_j)\\
    &=d_g(x,\gamma_j(t))
         +d_g(p,q_j)-t.
\end{align*}
Hence
\[
    d_g(x,q_j)-d_g(p,q_j)
    \leq d_g(x,\gamma_j(t))-t.
\]
Letting $j\to\infty$, we obtain
\[
    \limsup_{j\to\infty}
    \bigl(d_g(x,q_j)-d_g(p,q_j)\bigr)
    \leq d_g(x,\gamma(t))-t.
\]
Letting $t\to\infty$ and using \eqref{ray_busemann}, we conclude that
\[
    \limsup_{j\to\infty}
    \bigl(d_g(x,q_j)-d_g(p,q_j)\bigr)
    \leq -b_\gamma(x)
    =r(p)-r(x).
\]
Interchanging $p$ and $x$ gives
\[
    \liminf_{j\to\infty}
    \bigl(d_g(x,q_j)-d_g(p,q_j)\bigr)
    \geq r(p)-r(x).
\]
This proves \eqref{normalized_distance_limit}.
\end{proof}

\begin{proof}[Proof of Theorem \ref{spherical}]
Consider the spherical Busemann function
\[
    \hat b_p(x)
    :=\lim_{t\to\infty}
    \bigl(t-d_g(x,S_t(p))\bigr),
\]
where
\[
    S_t(p)=\{q\in M:d_g(p,q)=t\}.
\]
For each $t>0$, choose $q_t\in S_t(p)$ such that
\[
    d_g(x,q_t)=d_g(x,S_t(p)).
\]
Since $d_g(p,q_t)=t$, the points $q_t$ escape every compact set as $t\to\infty$. Applying \eqref{normalized_distance_limit}, we obtain
\begin{align*}
    \hat b_p(x)
    &=\lim_{t\to\infty}
      \bigl(t-d_g(x,q_t)\bigr)\\
    &=\lim_{t\to\infty}
      \bigl(d_g(p,q_t)-d_g(x,q_t)\bigr)\\
    &=r(x)-r(p).
\end{align*}

Thus
\[
    \hat b_p(x)=b_p(x)
    =r(x)-r(p).
\]

\end{proof}

\section{A criterion for positive Ricci curvature}\label{criterion2}
In this section we give a criterion of functions $h,f$ to guarantee positive Ricci curvature. The idea is to perturb a metric with nonnegative Ricci curvature a little bit.
\subsection{The idea}\label{idea}
We start from a warped-product metric with nonnegative Ricci curvature: 
\begin{equation}\label{g_0}
    h_0=1,\qquad
    f_0(r)=\frac{r}{(1+r^2)^{1/4}},\qquad
    g_0=dz^2+(dr^2+f_0^2d\theta^2).
\end{equation}
The same warping function is used in \cite{Wei88} to guarantee sufficient positive curvature, notice that $f_0$ also satisfies $(f_0)^2<r$ in condition \ref{i} of section \ref{nonproper_conditions}. The sectional curvatures of planes containing the product direction $\partial_z$ vanish.
The remaining sectional curvature is $-f_0''/f_0$.
We calculate that
\[
    f_0'
    =\frac{2+r^2}{2(1+r^2)^{5/4}},
    \qquad
    f_0''
    =-\frac{r(6+r^2)}{4(1+r^2)^{9/4}}.
\]
Consequently, under the orthonormal frame ordered
as $r,z,\theta$,
\begin{equation}
    \operatorname{Ric}_{g_0}
    =
    \begin{pmatrix}
        \kappa & 0 & 0\\
        0 & 0 & 0\\
        0 & 0 & \kappa
    \end{pmatrix},
    \qquad
    \kappa
    =-\frac{f_0''}{f_0}
    =\frac{6+r^2}{4(1+r^2)^2}
    \geq\frac{1}{4(1+r^2)}.
    \label{background_ricci}
\end{equation}

We want to perturb the metric $g_0$ a little bit to a positive Ricci curved metric. The perturbation must change the zero eigenvalue to positive in the $z$-direction while preserving the other two positive eigenvalues. Note that although the metric $g_0$ already has nonnegative Ricci curvature, the quotient space metric $dz^2+dr^2$ does not satisfy conditions \ref{i}, \ref{ii}, \ref{iii}, \ref{iv} in section \ref{nonproper_conditions}. Thus we need to perturb both $g_0$ and $f_0$. We denote 
\begin{equation}
\begin{aligned}
    &h=h_0-a=1-a,\qquad f=f_0(1-b),\\[4pt]
    &g=dr^2+h^2dz^2+f^2d\theta^2
      =dr^2+(1-a)^2dz^2+f_0^2(1-b)^2d\theta^2.
\end{aligned}
\label{perturbed_metric}
\end{equation}
be the perturbed metric, and denote 
\begin{equation}\label{w}
   w=\frac{f_0'}{f_0} 
    = \frac{2+r^2}{2r(1+r^2)}.
\end{equation}

For convenience, multiply the Ricci curvature tensor $\operatorname{Ric}$ by $h^2(1-b)$ and define the normalized Ricci tensor by
\[
    S=h^2(1-b)\operatorname{Ric}
\]
Since $h^2(1-b)>0$, the positive definiteness of $S$ is equivalent to that of $\operatorname{Ric}$.

By the Ricci curvature formula at the end of section \ref{formulas}, the matrix of $S$ with respect to the orthogonal basic $\{e_1,e_2,e_3\}$ is
\begin{equation}
    S=
    \begin{pmatrix}
        S_{11}&S_{12}&0\\
        S_{12}&S_{22}&0\\
        0&0&S_{33}
    \end{pmatrix},
    \qquad
    S_{ij}=h^2(1-b)\operatorname{Ric}_{ij}.
    \label{normalized_ricci_matrix}
\end{equation}
where
\begin{equation}\label{S_{11}}
    S_{11}
    =h^2(1-b)\kappa
      +h^2(b_{rr}+2wb_r)
      +h(1-b)a_{rr},
\end{equation}
\begin{equation}\label{S_{22}}
    S_{22}
    =h(1-b)(a_{rr}+wa_r)
      +b_{zz}-ha_rb_r+h^{-1}a_zb_z,
\end{equation}
\begin{equation}\label{S_{12}}
    S_{12}
    =h(b_{rz}+wb_z)+a_rb_z,
\end{equation}
\begin{equation}
    S_{33}
    =h^2(1-b)\kappa
      +h^2(b_{rr}+2wb_r)+h(1-b)wa_r
      +b_{zz}-ha_rb_r+h^{-1}a_zb_z.
\end{equation}
In particular, the last entry can also be written as
\begin{equation}
    S_{33}\label{S_{33}}
    =h^2(1-b)\kappa
     +h^2(b_{rr}+2wb_r)
     -h(1-b)a_{rr}+S_{22}.
\end{equation}
and $S$ is positive definite if and only if
\begin{equation}
    S_{11}>0,\qquad
    S_{11}S_{22}-S_{12}^2>0,\qquad
    S_{33}>0.
    \label{S_positivity}
\end{equation}

Let us consider a one-parameter family of metrics 
\[
    h_\tau=1-\tau a,\qquad
    f_\tau=f_0(1-\tau b),
\]
where $\tau=0$ corresponds to the background metric
$g_0$ and $\tau=1$ corresponds to the perturbed
metric $g$. Because $S_{22}\big|_{g_0}=0$ and we want  
 $S_{22}\big|_{g}>0$, it is natural to require  $\frac{d}{d\tau}S_{22}(\tau)>0$ and the first order derivative of $S_{22}$ can control higher order derivatives. Computing the first variation of $S_{22}(\tau)$ gives:
 \begin{equation}
    L:=
    \left.\frac{d}{d\tau}S_{22}(\tau)
    \right|_{\tau=0}
    =a_{rr}+wa_r+b_{zz}.
\end{equation}

\subsection{The criterion}\label{positive_ricci}
Now we can give the criterion to guarantee positive Ricci curvature:

\begin{thm}\label{Ricci}
Under condition:
\begin{enumerate}[label=(\roman*), resume]
\item \label{v} \textbf{Positive Ricci}. 
We require $0\leq a,b\leq 1/2$ in \eqref{perturbed_metric} and, for all $r>0$,
\begin{align}
    L:=a_{rr}+wa_r+b_{zz}
    &>0,
    \label{linearized_axial_ricci}\\
    |a_{rr}|+|b_{rr}+2wb_r|
    &\leq\frac{\kappa}{16},
    \label{transverse_control}\\
    (a+b)|a_{rr}+wa_r|
    +|a_rb_r|+2|a_zb_z|
    &\leq\frac{L}{2},
    \label{axial_error_control}\\
    \left(|b_{rz}+wb_z|+|a_rb_z|\right)^2
    &\leq\frac{\kappa L}{64}.
    \label{mixed_control}
\end{align}
Moreover, for all $z\in\mathbb{R}$, we require
\begin{equation}
    a_{rr}(0,z)>0.
    \label{axis_positivity}
\end{equation}
\end{enumerate}

Then the metric in \eqref{perturbed_metric} has strictly positive Ricci curvature.
\end{thm}

\begin{proof}
It suffices to prove that $S$ is positive definite, that is:
\begin{equation}\label{positive}
    S_{11}>0,\qquad
    S_{11}S_{22}-S_{12}^2>0,\qquad
    S_{33}>0.
\end{equation}

Since $0\leq a,b\leq 1/2$ and $h=1-a$, we have
\[
    \frac12\leq h\leq 1,\qquad
    \frac12\leq 1-b\leq 1,\qquad
    h^2(1-b)\geq\frac18.
\]
By \eqref{transverse_control}, we obtain
\begin{align*}
    S_{11}
    &=h^2(1-b)\kappa
      +h^2(b_{rr}+2wb_r)
      +h(1-b)a_{rr}\\
    &\geq\frac{\kappa}{8}
      -|b_{rr}+2wb_r|-|a_{rr}|\\
    &\geq\frac{\kappa}{8}
      -\frac{\kappa}{16}=\frac{\kappa}{16}>0.
\end{align*}
Similarly,
\begin{align*}
    S_{33}
    &=h^2(1-b)\kappa
      +h^2(b_{rr}+2wb_r)-h(1-b)a_{rr}+S_{22}\\
    &\geq\frac{\kappa}{8}
      -|b_{rr}+2wb_r|-|a_{rr}|+S_{22}\\
    &\geq\frac{\kappa}{16}+S_{22}.
\end{align*}
Thus the positivity of $S_{22}$ also implies the positivity of $S_{33}$.

By \eqref{linearized_axial_ricci}
\[
    L=a_{rr}+wa_r+b_{zz}>0.
\]
and
\begin{align*}
    S_{22}-L
    &=\bigl(h(1-b)-1\bigr)(a_{rr}+wa_r)-ha_rb_r+h^{-1}a_zb_z\\
    &=-(a+b-ab)(a_{rr}+wa_r)-ha_rb_r+h^{-1}a_zb_z.
\end{align*}
Since $0\leq a,b\leq 1/2$ and
$1/2\leq h\leq 1$, it follows that
\[
\begin{aligned}
    |S_{22}-L|
    &\leq(a+b)|a_{rr}+wa_r|+|a_rb_r|+2|a_zb_z|\\
    &\leq\frac{L}{2},
\end{aligned}
\]
where the last inequality follows from
\eqref{axial_error_control}.
Consequently,
\[
    S_{22}
    \geq L-|S_{22}-L|
    \geq\frac{L}{2}>0.
\]
and thus
\[
    S_{33}\geq\frac{\kappa}{16}
    +\frac{L}{2}>0.
\]

Since $h\leq 1$, we have
\begin{align*}
    |S_{12}|
    &=|h(b_{rz}+wb_z)+a_rb_z|\\
    &\leq|b_{rz}+wb_z|+|a_rb_z|.
\end{align*}
By \eqref{mixed_control},
\[
    S_{12}^2
    \leq
    \left(|b_{rz}+wb_z|+|a_rb_z|\right)^2
    \leq\frac{\kappa L}{64}.
\]
Therefore,
\begin{align*}
    S_{11}S_{22}-S_{12}^2
    &\geq
    \frac{\kappa}{16}\frac{L}{2}
    -\frac{\kappa L}{64}\\
    &=\frac{\kappa L}{64}>0.
\end{align*}

Thus we established \eqref{positive} for $r>0$. It remains to prove Ricci positivity along the
$z$-axis. By condition \ref{i} in \ref{nonproper_conditions} and the expression of $f_0$, $a$ and $b$ are smooth functions of $(r^2,z)$ satisfying $a(0,z)=b(0,z)=0$. Moreover, along the axis,
\[
    a_r=b_r=a_z=b_z=b_{zz}=b_{rz}=0,
    \qquad h=1,\qquad \kappa=\frac32.
\]
 Since $w=r^{-1}+O(r)$, we have
\[
    \lim_{r\to0}wa_r=a_{rr}(0,z),\qquad
    \lim_{r\to0}wb_r=b_{rr}(0,z),\qquad
    \lim_{r\to0}wb_z=0.
\]
Substituting these into the expressions for $S_{ij}$ yields
\[
\begin{aligned}
    \lim_{r\to0}S_{11}
    &=\frac32+3b_{rr}(0,z)+a_{rr}(0,z),\\
    \lim_{r\to0}S_{22}
    &=2a_{rr}(0,z),\\
    \lim_{r\to0}S_{12}
    &=0,\\
    \lim_{r\to0}S_{33}
    &=\frac32+3b_{rr}(0,z)+a_{rr}(0,z).
\end{aligned}
\]
Taking the limit in \eqref{transverse_control}, we obtain
\[
    |a_{rr}(0,z)|+3|b_{rr}(0,z)|
    \leq\frac{3}{32}.
\]
Hence
\[
    \lim_{r\to0}S_{11}
    =\lim_{r\to0}S_{33}
    \geq\frac{45}{32}>0.
\]
By \eqref{axis_positivity}, we also have
\[
    \lim_{r\to0}S_{22}=2a_{rr}(0,z)>0.
\]
\end{proof}

\section{The explicit metric}\label{metric}
In this section we give the specific functions $h(r,z)$ and $f(r,z)$ that satisfy conditions \ref{i}, \ref{ii}, \ref{iii}, \ref{iv} in section \ref{nonproper_conditions} and condition \ref{v} in Theorem \ref{Ricci}.

\subsection{The idea of constructing $h$}\label{h}
We first construct the function $h$. Since \(h=1-a\), the requirements on \(h\) in condition \ref{i} of section \ref{nonproper_conditions} are that \(a\) be smooth in \((r^2,z)\), \(0\le a\le 1/2\) and $a(0,z)=0$. Conditions  \ref{ii} and  \ref{iii} of section \ref{nonproper_conditions} require \(a_r>0\) for \(r>0\) and, for every \(0<m<M<\infty\), a positive lower bound for
\[
    -rh_r=ra_r
    \qquad\text{whenever}\qquad
    r\ge R,\quad m\le\frac{|z|}{r}\le M.
\]

\subsubsection{A key observation}

The region $ m\le\frac{|z|}{r}\le M$ suggests that we use the ratio $u=\frac{|z|}{r}$ as variable and consider a perturbation of the form
\[
    a(r,z)=\epsilon P(u),
\]
where $P$ is a smooth positive function to be determined
and $\epsilon>0$ is a small constant.

A direct computation gives
\[
    u_r=-\frac{|z|}{r^2}=-\frac{u}{r}.
\]
Consequently,
\begin{align*}
    a_r
    &=\epsilon P'(u)u_r
    =-\frac{\epsilon}{r}uP'(u).
\end{align*}
In particular,
\[
    -rh_r=ra_r=-\epsilon uP'(u).
\]
Thus the radial derivative $h_r$ appearing in condition \ref{ii} and \ref{iii} of section \ref{nonproper_conditions} depends only on one single variable $u$. For $z\neq0$, condition \ref{ii} is equivalent to requiring
\[
    P'(u)<0\qquad\text{for all }u>0.
\]
Moreover, under this assumption, for every
$0<m<M<\infty$ and every $R>0$, we have
\begin{align*}
    \inf_{\{r\geq R,\,mr\leq |z|\leq Mr\}}(-rh_r)
    &=\epsilon\min_{m\leq u\leq M}\{-uP'(u)\}
    >0,
\end{align*}
Since $-uP'(u)$ is continuous and positive on the compact
interval $[m,M]$. Hence condition \ref{iii} follows immediately from the same requirement on $P$.

Furthermore, if $P$ is positive and bounded, since we require that $P$ is decreasing, then for sufficiently small $\epsilon>0$,
\[
    0<a=\epsilon P(u)\leq\epsilon P(0)\leq\frac12,
\]
which gives the desired uniform bounds for $h$ in
condition \ref{i}.

However, the variable $u=|z|/r$ is singular at $r=0$
and is not smooth at $z=0$. To obtain a smooth variable which shares similar properties as above, we take
\[
    u=\sqrt{\frac{1+z^2}{1+r^2}},
    \qquad
    a(r,z)=\epsilon P(u).
\]
Then \(u>0\) is smooth in \((r^2,z)\), and \(u\sim |z|/r\) uniformly on each sector in condition \ref{iii} as \(r\to\infty\). Differentiating at fixed \(z\) gives
\[
    u_r=-\frac{r}{1+r^2}u,
    \qquad
    ru_r=-\frac{r^2}{1+r^2}u.
\]
If we write
\[
    q=\frac{r^2}{1+r^2},
\]
then
\[
    ru_r=-qu,
\]
and the chain rule yields
\[
    ra_r=-\epsilon q uP'(u).
\]

Suppose \(P\in C^\infty([0,\infty))\) satisfies
\[
    P(t)>0,\qquad P'(t)<0
    \qquad(t>0).
\]
Then \(a\) is smooth in \((r^2,z)\) and \(0<a\le\epsilon P(0)\le1/2\) for \(0<\epsilon\le 1/(2P(0))\). This gives the smoothness and size bounds for \(h\) in condition \ref{i}.
Since \(q>0\) for \(r>0\) and \(u>0\) everywhere, we have \(ra_r>0\), proving condition \ref{ii}. Finally, if \(r\ge1\) and \(mr\le |z|\le Mr\), then
\[
    q\ge\frac12,\qquad
    \frac{m^2}{2}\le m^2q\le u^2
    \le\frac{1+M^2r^2}{1+r^2}\le 1+M^2.
\]
It follows that
\[
    \inf_{\substack{r\ge1\\ mr\le |z|\le Mr}}(-rh_r)
    \ge \frac{\epsilon}{2}
    \min_{m/\sqrt{2}\le t\le\sqrt{1+M^2}}
    [-tP'(t)]>0,
\]
which proves condition \ref{iii} with \(R=1\).

\subsubsection{The asymptotic behavior near $z$-axis}

We next consider condition \ref{iv} in section \ref{nonproper_conditions}, which determines the
asymptotic behavior of $P$ at infinity. Differentiating $u_r$ once more, we obtain
\begin{align*}
    u_{rr}
    =-\frac{1-r^2}{(1+r^2)^2}u
      -\frac{r}{1+r^2}u_r=\frac{2r^2-1}{(1+r^2)^2}u
    =\frac{(3q-1)u}{1+r^2}.
\end{align*}
Consequently,
\begin{align*}
    a_{rr}
    &=\epsilon\left(P''(u)u_r^2+P'(u)u_{rr}\right)\\
    &=\frac{\epsilon}{1+r^2}
    \left(qu^2P''(u)+(3q-1)uP'(u)\right).
\end{align*}
Recall that the Gaussian curvature of $(N,g_N)$ is given by
\[
    K_N=-\frac{h_{rr}}{h}=\frac{a_{rr}}{h}.
\]
It follows that
\begin{align*}
    z^2K_N
    &=\frac{\epsilon}{h}\frac{z^2}{1+r^2}
    \left(qu^2P''(u)+(3q-1)uP'(u)\right)\\
    &=\frac{\epsilon}{h}\frac{z^2}{1+z^2}u^2
    \left(qu^2P''(u)+(3q-1)uP'(u)\right).
\end{align*}
Observe that whenever $|z|\to\infty$ and $r/|z|\to0$,
we have
\[
    u\to\infty,\qquad
    \frac{z^2}{1+z^2}\to1.
\]
Since $1/2\leq h\leq1$, condition \ref{iv} will follow if
\begin{equation}\label{P_infty}
    u^2\left(qu^2P''(u)+(3q-1)uP'(u)\right)
    \longrightarrow+\infty
\end{equation}
as $u\to\infty$, uniformly in $q\in[0,1]$. 

In order to determine the asymptotic behavior of $P$, suppose that
\[
    P(u)=u^{-\alpha}
\]
for sufficiently large $u$.
Then
\[
    P'(u)=-\alpha u^{-\alpha-1},
    \qquad
    P''(u)=\alpha(\alpha+1)u^{-\alpha-2}.
\]
Substituting into the expression \eqref{P_infty}, we obtain
\begin{align*}
    z^2K_N
    &=
    \frac{\epsilon}{h}
    \frac{z^2}{1+z^2}
    \left(q\alpha(\alpha+1)-(3q-1)\alpha\right)
    u^{2-\alpha}\\
    &=
    \frac{\epsilon}{h}
    \frac{z^2}{1+z^2}
    \alpha\bigl(1+(\alpha-2)q\bigr)u^{2-\alpha}.
\end{align*}
In order for $u^{2-\alpha}$ to tend to infinity, we require
$\alpha<2$. On the other hand, since $0\leq q\leq1$, we have
\[
    \alpha\bigl(1+(\alpha-2)q\bigr)
    \geq\alpha(\alpha-1).
\]
Hence $\alpha>1$ ensures that the coefficient of
$u^{2-\alpha}$ is uniformly positive.
Combining these two requirements, we obtain
\[
    1<\alpha<2.
\]
So we can choose $\alpha=3/2$.

To ensure smoothness and boundedness at $u=0$ while
preserving the same asymptotic behavior at infinity,
we take
\begin{equation}\label{P}
    P(u)=(1+u)^{-3/2}.
\end{equation}
Then
\[
    P'(u)=-\frac32(1+u)^{-5/2},
    \qquad
    P''(u)=\frac{15}{4}(1+u)^{-7/2}.
\]
In particular, $0<P\leq1$ and $P'<0$.
A direct computation gives
\begin{align*}
    z^2K_N
    &=
    \frac{\epsilon}{h}
    \frac{z^2}{1+z^2}u^2
    \left(
        \frac{15qu^2}{4(1+u)^{7/2}}
        -\frac{3(3q-1)u}{2(1+u)^{5/2}}
    \right)\\
    &=
    \frac{3\epsilon}{2h}
    \frac{z^2}{1+z^2}
    \frac{u^3}{(1+u)^{7/2}}
    \left[
        \left(1-\frac q2\right)u+1-3q
    \right]\\
    &\geq
    \frac{3\epsilon}{2h}
    \frac{z^2}{1+z^2}
    \frac{u^3}{(1+u)^{7/2}}
    \left(\frac u2-2\right),
\end{align*}
where the last inequality follows from $0\leq q\leq1$.
Since $u\to\infty$ whenever $|z|\to\infty$ and
$r/|z|\to0$, and
\[
    \frac{u^3}{(1+u)^{7/2}}
    \left(\frac u2-2\right)
    \sim\frac12 u^{1/2}\to+\infty,
\]
we conclude that
\[
    z^2K_N\to+\infty.
\]
This verifies condition \ref{iv}. Notice that condition   \ref{iv} holds no matter how small $\epsilon$ is, so choosing very small $\epsilon$ to guarantee a positive Ricci curvature will not affect what we already have.  

\subsubsection{The boundary condition}

Finally, it remains to satisfy the boundary condition $a(0,z)=0$ in condition \ref{i}. Since
\[
    u(0,z)=\sqrt{1+z^2},
\]
we set $v=\sqrt{1+z^2}$ and modify $a(r,z)$ by subtracting its value on the $z$-axis, namely,
\begin{equation}
    a(r,z)=\epsilon\bigl(P(u)-P(v)\bigr).
\end{equation}
Clearly, $a(0,z)=0$, and $a$ is smooth in $(r^2,z)$.
Moreover, since $0<u\leq v$ and $P$ is strictly decreasing,
we have
\[
    0\leq a(r,z)\leq\epsilon P(u)\leq\epsilon.
\]
Consequently, for $0<\epsilon\leq1/2$,
\[
    \frac12\leq h=1-a\leq1,
    \qquad h(0,z)=1.
\]

Since $P(v)$ is independent of $r$, this modification
leaves both $a_r$ and $a_{rr}$ unchanged.
In particular, conditions \ref{ii} and \ref{iii} remain valid.
Furthermore, the preceding estimates give
\[
    z^2a_{rr}\to+\infty
    \qquad\text{as}\qquad
    |z|\to\infty,\quad \frac{r}{|z|}\to0.
\]
Together with the uniform bounds on $h$, this implies
\[
    z^2K_N=\frac{z^2a_{rr}}{h}\to+\infty.
\]
Thus condition \ref{iv} is also preserved.

We also observe that the choice of $P$ automatically
satisfies the positivity condition on the axis \eqref{axis_positivity} required in the Ricci curvature criterion. Indeed,
\[
    a_{rr}
    =\frac{\epsilon}{1+r^2}
    \left(qu^2P''(u)+(3q-1)uP'(u)\right).
\]
Since $q=0$ and $u=v$ at $r=0$, we obtain
\[
    a_{rr}(0,z)=-\epsilon vP'(v).
\]
As $v>0$, we have
\[
    a_{rr}(0,z)>0
    \quad\Longleftrightarrow\quad
    P'(v)<0.
\]

\subsection{The idea of constructing $f$}\label{f}
We now turn to the choice of the second warping function $f$.
Recall that
\[
    f(r,z)=f_0(r)(1-b(r,z)),
    \qquad
    f_0(r)=\frac{r}{(1+r^2)^{1/4}}.
\]
In the Ricci curvature computation, we need
\[
    w=\frac{f_0'}{f_0}
    =\frac{2+r^2}{2r(1+r^2)}
    =\frac1r\left(1-\frac q2\right).
\]
Since the background metric has vanishing Ricci curvature
in the $z$-direction, our first task is to ensure the positivity of the first variation
\[
    L=a_{rr}+wa_r+b_{zz}.
\]

\subsubsection{Compensate for negative curvature}

We first examine the contribution from the perturbation $a$.
Recall that
\[
    a_r=-\frac{\epsilon r}{1+r^2}uP'(u),
\]
and
\[
    a_{rr}
    =\frac{\epsilon}{1+r^2}
    \left(qu^2P''(u)+(3q-1)uP'(u)\right).
\]
Substituting these expressions, we obtain
\begin{align}\label{a_rr+wa_r_old}
    a_{rr}+wa_r
    &=
    \frac{\epsilon}{1+r^2}
    \left[
        qu^2P''(u)+(3q-1)uP'(u)
        -\left(1-\frac q2\right)uP'(u)
    \right]\\
    &=
    \frac{\epsilon}{1+r^2}
    \left[
        qu^2P''(u)
        +\left(\frac72q-2\right)uP'(u)
    \right]\\
    &=
    \frac{\epsilon}{1+r^2}
    \left[
        (1-q)(-2uP'(u))
        +q\left(u^2P''(u)+\frac32uP'(u)\right)
    \right].
\end{align}
Since $P'(u)<0$ and $0\leq q<1$, the first term
in the bracket is always positive.
The sign of the second term, however, depends on
the choice of $P$.

For our choice $P(u)=(1+u)^{-3/2}$, a direct computation
gives
\begin{align*}
    u^2P''(u)+\frac32uP'(u)
    &=
    \frac{15u^2}{4(1+u)^{7/2}}
    -\frac{9u}{4(1+u)^{5/2}}=
    \frac{3u(2u-3)}{4(1+u)^{7/2}}.
\end{align*}
In particular,
\[
    u^2P''(u)+\frac32uP'(u)
    \begin{cases}
        <0, & 0<u<\frac32,\\[2mm]
        =0, & u=\frac32,\\[2mm]
        >0, & u>\frac32.
    \end{cases}
\]
Therefore,
\begin{equation}\label{a_rr+wa_r}
    a_{rr}+wa_r
    =
    \frac{\epsilon}{1+r^2}
    \left[
        \frac{3(1-q)u}{(1+u)^{5/2}}
        +\frac{3qu(2u-3)}{4(1+u)^{7/2}}
    \right].
\end{equation}

Although the first term is positive, its coefficient
$1-q$ tends to zero as $r\to\infty$.
In fact, for any fixed $z\in\mathbb R$, we have
$q\to1$ and $u\to0$ as $r\to\infty$, and hence
\begin{equation}\label{0_negative}
    \frac{1+r^2}{\epsilon u}(a_{rr}+wa_r)
    =
    \frac{3(1-q)}{(1+u)^{5/2}}
    +\frac{3q(2u-3)}{4(1+u)^{7/2}}
    \longrightarrow-\frac94.
\end{equation}
Thus $a_{rr}+wa_r<0$ for all sufficiently large $r$
at each fixed height $z$.

Consequently, perturbing $h$ alone is insufficient
to achieve positive Ricci curvature. This requires us to perturb the function $f$, whose contribution $b_{zz}$ compensates for the negative part of
$a_{rr}+wa_r$ so that
\[
    L=a_{rr}+wa_r+b_{zz}>0.
\]

We construct the function $b$ to be 
\begin{equation}
b=\epsilon q B(u)
\end{equation}
for some smooth bounded positive function $B$, where 
$$q=\frac{r^2}{1+r^2}.$$
There are two reasons for choosing this form. First, $b$ and $a_{rr}+wa_r$ in \eqref{a_rr+wa_r} have the same factor $\epsilon/1+r^2$ and since $q$ is independent of $z$, $b_{zz}$ only depends on derivatives of $B$ and $u$, thus this form of functions facilitates computations; Secondly, recall in condition \ref{i} of section \ref{nonproper_conditions}, we require that f is a smooth function of $r^2$ and $z$, $\left.f/r\right|_{r=0}=1$ and $0<f^2<r$. Notice that $f_0(r)=r/(1+r^2)^{1/4}$ already satisfies these two conditions. Because 
$$q=\frac{r^2}{1+r^2}=r^2(1-r^2+r^4-\cdots)$$
is a smooth function of $r^2$ with vanishing value at $r=0$, if we choose $b=\epsilon qB(u)$ and $f=f_0(1-b),$ then $f$ is a smooth function of $r^2$ and $z$ and $\left.f/r\right|_{r=0}=1$, then because $q$ and $B$ are positive and bounded, for sufficient small $\epsilon$, the requirement  $0<f^2<f_0^2<r$ is always satisfied. Thus our choice of $f$ will automatically satisfy condition \ref{i}.  

\subsubsection{Reduce to differential inequalities}

Next we construct the function $B$. Recall that
\[
    a_{rr}+wa_r
    =
    \frac{\epsilon}{1+r^2}
    \left[
        (1-q)(-2uP'(u))
        +q\left(u^2P''(u)+\frac32uP'(u)\right)
    \right].
\]
For convenience, we write
\begin{equation}\label{R(u)}
    R(u)=u^2P''(u)+\frac32uP'(u)
    =\frac{3u(2u-3)}{4(1+u)^{7/2}}.
\end{equation}
The first term in the bracket is always positive. The potentially negative contribution is therefore by $R(u)$.

Recall that
\[
    u=\sqrt{\frac{1+z^2}{1+r^2}}.
\]
Differentiating with respect to $z$, we obtain
\begin{align*}
    u_z
    &=\frac{z}{\sqrt{1+r^2}\sqrt{1+z^2}},\\
    u_{zz}
    &=\frac{1}{\sqrt{1+r^2}}
    \left(
        \frac{1}{\sqrt{1+z^2}}
        -\frac{z^2}{(1+z^2)^{3/2}}
    \right)\\
    &=\frac{1}{\sqrt{1+r^2}(1+z^2)^{3/2}}\\
    &=\frac{1}{(1+r^2)(1+z^2)u}.
\end{align*}
In particular,
\[
    (1+r^2)u_z^2=\frac{z^2}{1+z^2},
    \qquad
    (1+r^2)u_{zz}=\frac{1}{(1+z^2)u}.
\]

As discussed above, we consider
\[
    b(r,z)=\epsilon qB(u),
\]
where $B$ is a smooth, bounded and positive function
to be determined. By the chain rule,
\begin{align*}
    b_z
    &=\epsilon qB'(u)u_z,\\
    b_{zz}
    &=\epsilon q
    \left(B''(u)u_z^2+B'(u)u_{zz}\right)\\
    &=\frac{\epsilon q}{1+r^2}
    \left(
        \frac{z^2}{1+z^2}B''(u)
        +\frac{1}{1+z^2}\frac{B'(u)}{u}
    \right).
\end{align*}
It follows that
\begin{align*}
    L
    &=a_{rr}+wa_r+b_{zz}\\
    &=\frac{\epsilon}{1+r^2}
    \left[
        (1-q)(-2uP'(u))+qR(u)
        +\frac{qz^2}{1+z^2}B''(u)
        +\frac{q}{1+z^2}\frac{B'(u)}{u}
    \right].
\end{align*}
Using the identity
\[
    R(u)=\frac{z^2}{1+z^2}R(u)
    +\frac{1}{1+z^2}R(u),
\]
we obtain
\begin{align}\label{L}
    \frac{1+r^2}{\epsilon}L
    &=(1-q)\bigl(-2uP'(u)\bigr)\\
    &\quad
    +\frac{qz^2}{1+z^2}
    \left(R(u)+B''(u)\right)\\
    &\quad
    +\frac{q}{1+z^2}
    \left(R(u)+\frac{B'(u)}{u}\right).
\end{align}
Observe that all three coefficients are nonnegative and
satisfy
\[
    (1-q)+\frac{qz^2}{1+z^2}
    +\frac{q}{1+z^2}=1.
\]
Thus $(1+r^2)L/\epsilon$ is a convex combination of three functions of $u$ alone. Since $-2uP'(u)>0$, in order to ensure $L>0$, it suffices to choose $B$ satisfying
\begin{equation}\label{B_positivity}
    \begin{aligned}
        R(u)+B''(u)&>0,\\
        R(u)+\frac{B'(u)}{u}&>0
    \end{aligned}
    \qquad\text{for all }u>0.
\end{equation}
Hence the problem of ensuring $L>0$ in \eqref{linearized_axial_ricci} reduces to two one-variable differential inequalities for $B$. 

By \eqref{0_negative}, we first determine the desired behavior of $B$ near $u=0$, where the curvature compensation is needed. Consider a power function
\[
    B(u)=cu^\beta,
    \qquad c>0.
\]
Then
\[
    B''(u)=c\beta(\beta-1)u^{\beta-2},
    \qquad
    \frac{B'(u)}{u}=c\beta u^{\beta-2}.
\]
Since $R(u)\sim-\frac94u$ as $u\to0$ by the expressions of $R(u)$ in \eqref{R(u)}, it is natural to require that both $B''(u)$ and $B'(u)/u$ have the same order as $R(u)$ near the origin.
This leads to
\[
    \beta-2=1,
    \qquad\text{that is,}\qquad
    \beta=3.
\]
In this case,
\begin{align*}
    R(u)+B''(u)
    &=\left(6c-\frac94\right)u+O(u^2),\\
    R(u)+\frac{B'(u)}{u}
    &=\left(3c-\frac94\right)u+O(u^2).
\end{align*}
Hence both inequalities in \eqref{B_positivity} hold near $u=0$ provided
that $c>3/4$. For simplicity, we take $c=1$.

\subsubsection{The function we choose}

However, the choice $B(u)=u^3$ is unbounded as $u\to\infty$, We therefore seek a smooth, bounded and nonnegative function satisfying
\[
    B(u)\sim u^3\qquad\text{as }u\to0.
\]

To obtain a convenient algebraic expression compatible
with the previously chosen function $P$ in \eqref{P}, we introduce
\begin{equation}
    y=(1+u)^{-1/2}\in(0,1),
\end{equation}
so that
\begin{equation}
    P(u)=(1+u)^{-3/2}=y^3.
\end{equation}
Observe that
\[
    1-y
    =1-\frac{1}{\sqrt{1+u}}
    =\frac{u}{\sqrt{1+u}(1+\sqrt{1+u})}
    =\frac12u+O(u^2)
\]
as $u\to0$. Consequently,
\[
    (1-y)^3=\frac18u^3+O(u^4).
\]
On the other hand, $0<1-y<1$ for all $u>0$. These observations motivate the choice
\begin{equation}
    B(u)=8(1-y)^3
    =8\left(1-\frac1{\sqrt{1+u}}\right)^3.
\end{equation}
Then $B$ is smooth, nonnegative and uniformly bounded, with
\[
    B(u)=u^3+O(u^4)\quad\text{as }u\to0,
    \qquad
    \lim_{u\to\infty}B(u)=8.
\]

The convenience for choosing these expressions of $P$ and $B$ is, at first, both functions admit particularly simple expressions in the same variable $y$,
\begin{equation}
    P(u)=y^3,
    \qquad
    B(u)=8(1-y)^3,
\end{equation}
and also, 
\begin{equation}
    \frac{dy}{du}=-\frac12y^3,
\end{equation}
thus differentiation with respect to $u$ can be changed into polynomials of $y$, which considerably simplifies the verification of \eqref{B_positivity} and all other inequalities.

\subsection{The explicit functions}\label{explicit}

In this final section, we summarize the construction of functions $h$ and $f$ in \ref{h} and \ref{f}, give their explicit formulas and prove these functions satisfy the conditions \ref{i}, \ref{ii}, \ref{iii}, \ref{iv} in section \ref{nonproper_conditions} and condition \ref{v} in Theorem \ref{Ricci}. We summarize the above construction:
Let
\[
    u=\sqrt{\frac{1+z^2}{1+r^2}},
    \qquad
    v=\sqrt{1+z^2},
    \qquad
    y(t)=(1+t)^{-1/2},
    \qquad
    q=\frac{r^2}{1+r^2},
\]
and define
\[
    P(u)=y(u)^3,\quad
    P(v)=y(v)^3,\quad
    B(u)=8(1-y(u))^3.
\]
For a sufficiently small constant $\epsilon>0$, we set
\begin{align*}
    a(r,z)
    &=\epsilon(P(u)-P(v)),\\
    b(r,z)
    &=\epsilon qB(u),
\end{align*}
and
\begin{align*}
    h(r,z)&=1-a(r,z),\\
    f(r,z)&=f_0(1-b(r,z)).
\end{align*}
where $f_0$ is defined as in \eqref{g_0}. 
Since $u\leq v$, $P$ is decreasing, and
\[
    0<P\leq 1,\qquad 0\leq B\leq 8,\qquad 0\leq q\leq 1,
\]
we have
\[
    0\leq a\leq\epsilon,
    \qquad
    0\leq b\leq 8\epsilon.
\]
Therefore, for $0<\epsilon\leq 1/16$, we obtain
\[
    0\leq a,b\leq\frac12.
\] 
Thus by discussions in sections \ref{h} and \ref{f}, we already proved that the conditions \ref{i}, \ref{ii}, \ref{iii}, \ref{iv} required in section \ref{nonproper_conditions} and \ref{axis_positivity} of condition \ref{v} required in Theorem \ref{Ricci} are satisfied.

We remain to prove other inequalities required in condition \ref{v} of Theorem \ref{Ricci}. 

\subsubsection{Verify two differential inequalities}

First, we prove that \ref{linearized_axial_ricci} holds, that is, $L:=a_{rr}+wa_r+b_{zz}>0$. By \ref{B_positivity}, it suffices to verify the two differential inequalities
\begin{equation}
    \begin{aligned}
        R(u)+B''(u)&>0,\\
        R(u)+\frac{B'(u)}{u}&>0,
    \end{aligned}
    \qquad u>0,
\end{equation}
where
\[
    R(u)=u^2P''(u)+\frac32uP'(u).
\]

Since
\[
    y=(1+u)^{-1/2},
\]
we have
\[
    u=\frac{1-y^2}{y^2},
    \qquad
    \frac{dy}{du}=-\frac12y^3.
\]
Since $P(u)=y^3$, direct differentiation gives
\[
    P'(u)=-\frac32y^5,
    \qquad
    P''(u)=\frac{15}{4}y^7.
\]
Consequently,
\begin{align*}
    R(u)
    &=\frac{15}{4}u^2y^7-\frac94uy^5\\
    &=\frac{15}{4}y^3(1-y^2)^2
      -\frac94y^3(1-y^2)\\
    &=\frac34y^3(1-y)(1+y)(2-5y^2).
\end{align*}
Similarly, since $B(u)=8(1-y)^3$, we obtain
\begin{align*}
    B'(u)
    &=-24(1-y)^2\frac{dy}{du}\\
    &=12y^3(1-y)^2,
\end{align*}
and
\begin{align*}
    B''(u)
    &=12\left[
        3y^2(1-y)^2-2y^3(1-y)
    \right]\frac{dy}{du}\\
    &=6y^5(1-y)(5y-3).
\end{align*}
and
\[
    \frac{B'(u)}{u}
    =\frac{12y^5(1-y)^2}{1-y^2}
    =\frac{12y^5(1-y)}{1+y}.
\]
Observe that $R(u)$, $B''(u)$ and $B'(u)/u$
share the common positive factor $W(y)=y^3(1-y)$.

We first verify the first inequality in
\eqref{B_positivity}. Combining the above identities,
we obtain
\begin{align*}
    R(u)+B''(u)
    &=
    \frac34 W(y)
    \left[
        (1+y)(2-5y^2)+8y^2(5y-3)
    \right]\\
    &=
    \frac34 W(y)
    \left(2+2y-29y^2+35y^3\right).
\end{align*}
Completing the square gives
\begin{align*}
    2+2y-29y^2+35y^3
    &=
    35y\left(y-\frac12\right)^2
    +6y^2-\frac{27}{4}y+2\\
    &=
    35y\left(y-\frac12\right)^2
    +6\left(y-\frac9{16}\right)^2
    +\frac{13}{128}\\
    &\geq\frac{13}{128}.
\end{align*}
It follows that
\begin{equation}\label{B_positive_1}
    R(u)+B''(u)
    \geq\frac{39}{512} W(y)> \frac{1}{16} W(y) >0.
\end{equation}

For the second inequality in \eqref{B_positivity},
we have
\begin{align*}
    R(u)+\frac{B'(u)}{u}
    &=
    \frac34 W(y)
    \left[
        (1+y)(2-5y^2)+\frac{16y^2}{1+y}
    \right]\\
    &=
    \frac34 W(y)
    \left[
        2(1+y)
        +y^2\left(\frac{16}{1+y}-5(1+y)\right)
    \right].
\end{align*}
Since $0<y<1$, we have
\[
    \frac{16}{1+y}-5(1+y)
    \geq8-10=-2.
\]
Therefore,
\[
    2(1+y)
    +y^2\left(\frac{16}{1+y}-5(1+y)\right)
    \geq2+2y-2y^2
    \geq2.
\]
Consequently,
\begin{equation}\label{B_positive_2}
    R(u)+\frac{B'(u)}{u}
    \geq\frac32 W(y) >0.
\end{equation}

To get an uniform estimate of $L$, we also compute
\begin{equation}\label{-2uP'(u)}
-2u P'(u) = 3y^3(1-y^2)=3(1+y)W(r) \geq 3W(r).
\end{equation}

Thus by \eqref{L},\eqref{B_positive_1},\eqref{B_positive_2},\eqref{-2uP'(u)}, we have:
\begin{equation}\label{L_lower}
L\geq\frac{1}{16}\frac{\epsilon}{1+r^2}W(y)>0
\end{equation}
This proves \ref{linearized_axial_ricci}.

We repeat the remaining three inequalities  \eqref{transverse_control}, \eqref{axial_error_control} and \eqref{mixed_control} that need to be verified:
\begin{align}
    |a_{rr}|+|b_{rr}+2wb_r|
    &\leq\frac{\kappa}{16},
    \label{radial_inequality}\\
    (a+b)|a_{rr}+wa_r|+|a_rb_r|+2|a_zb_z|
    &\leq\frac{L}{2},
    \label{axial_inequality}\\
    \left(|b_{rz}+wb_z|+|a_rb_z|\right)^2
    &\leq\frac{\kappa L}{64}.
    \label{mixed_inequality}
\end{align}
where
\[
    \kappa=-\frac{f_0''}{f_0}
    =\frac{6+r^2}{4(1+r^2)^2}
    \geq\frac{1}{4(1+r^2)},
    \qquad
    w=\frac{f_0'}{f_0}
    =\frac{2+r^2}{2r(1+r^2)}
    =\frac{1}{r}\left(1-\frac q2\right)
    \leq\frac1r.
\]

By the estimate in \eqref{L_lower} we have 
\[
    L\geq\frac{\epsilon W(y)}{16(1+r^2)},
\]
and thus
\[
    \kappa L\geq\frac{\epsilon W(y)}{64(1+r^2)^2}.
\]

\subsubsection{Compute derivatives}
We first collect the derivative formulas needed to
verify the remaining three inequalities.
Direct differentiation gives
\begin{align*}
    u_r
    &=-\frac{ru}{1+r^2},
    &
    u_{rr}
    &=\frac{(3q-1)u}{1+r^2},\\
    u_z
    &=\frac{zu}{v^2},
    &
    u_{rz}
    &=-\frac{r}{1+r^2}u_z,\\
    q_r
    &=\frac{2r}{(1+r^2)^2},
    &
    q_{rr}
    &=\frac{2(1-3r^2)}{(1+r^2)^3},\\
    v_z
    &=\frac{z}{v}.
\end{align*}
In particular, since $z < v$, 
\[
    |u_z|\leq\frac{1}{\sqrt{1+r^2}},
    \qquad
    uu_z=\frac{z}{1+r^2}.
\]

Since $v$ is independent of $r$, the chain rule gives
\begin{align*}
    a_r
    &=\epsilon P'(u)u_r = -\frac{\epsilon r}{1+r^2}uP'(u),\\
    a_{rr}
    &=\epsilon\left(
        P''(u)u_r^2+P'(u)u_{rr}
    \right) = \frac{\epsilon}{1+r^2}
    \left[
        qu^2P''(u)+(3q-1)uP'(u)
    \right],\\
    a_z
    &=\epsilon\left(
        P'(u)u_z-P'(v)v_z
    \right) = \frac{\epsilon z}{v^2}
    \left[
        uP'(u)-vP'(v)
    \right].
\end{align*}

Similarly, since $q$ is independent of $z$, we obtain
\begin{align*}
    b_r
    &=\epsilon\left(
        q_rB(u)+qB'(u)u_r
    \right) = \frac{\epsilon r}{1+r^2}
    \left[
        2(1-q)B(u)-quB'(u)
    \right],\\
    b_{rr}
    &=\epsilon\left(
        q_{rr}B(u)+2q_rB'(u)u_r
        +qB''(u)u_r^2+qB'(u)u_{rr}
    \right)\\
    &=\frac{\epsilon}{1+r^2}
    \left[
        2(1-q)(1-4q)B(u)
        +q(7q-5)uB'(u)
        +q^2u^2B''(u)
    \right],\\
    b_z
    &=\epsilon qB'(u)u_z = \frac{\epsilon qzu}{v^2}B'(u)
    =\frac{\epsilon qz}{1+r^2}\frac{B'(u)}{u},\\
    b_{rz}
    &=\frac{\epsilon r}{1+r^2}
    \left[2(1-q)B'(u) u_z-
    q\bigl(u_z B'(u)+ uB''(u) u_z \bigr)\right]\\
    &=\frac{\epsilon r u_z}{1+r^2}
    \left[(2-3q)B'(u)-quB''(u)\right].
\end{align*}

In view of the lower bounds for $\kappa$ and $L$, we seek uniform upper bounds for
\[
    B(u),\qquad uB'(u),\qquad u^2B''(u),
\]
and upper bounds of order $W$ for
\[
    uP'(u),\qquad u^2P''(u),\qquad
    B'(u),\qquad \frac{B'(u)}{u},\qquad uB''(u).
\]
We call these terms \textit{blocks}

\subsubsection{Verify positive Ricci curvature}

Throughout the proof, $C$ denotes a positive constant
independent of $r$, $z$ and $\epsilon$, which may change
from line to line.

\medskip
\noindent
\textit{Step 1. Estimates for blocks.}

Using 
$$u=(1-y^2)/y^2,\qquad\frac{dy}{du}=-\frac12y^3.$$ 
and $W=y^3(1-y)$, direct computation gives
\begin{align*}
    uP'(u)
    &=-\frac32(1+y)W,\\
    u^2P''(u)
    &=\frac{15}{4}(1-y)(1+y)^2W,\\
    B'(u)
    &=12(1-y)W,\\
    \frac{B'(u)}{u}
    &=\frac{12y^2}{1+y}W,\\
    uB''(u)
    &=6(1-y^2)(5y-3)W.
\end{align*}
Since $0<y<1$, all the coefficients of $W$ are uniformly bounded. Hence
\begin{equation}\label{weighted_profile}
    \begin{aligned}
        |uP'(u)|+|u^2P''(u)|
        &\leq CW,\\
        |B'(u)|+\frac{|B'(u)|}{u}+|uB''(u)|
        &\leq CW.
    \end{aligned}
\end{equation}
Moreover, since $0\leq B\leq8$ and
\[
    uW=y(1-y^2)(1-y)\leq1,
\]
we also have
\begin{equation}\label{uniform_profile}
    |B(u)|+|uB'(u)|+|u^2B''(u)|\leq C.
\end{equation}

\medskip
\noindent
\textit{Step 2. Estimates for the derivatives of $a$ and $b$.}

Substituting \eqref{weighted_profile} and
\eqref{uniform_profile} into the preceding expressions
for the radial derivatives, and using $0\leq q<1$, we obtain
\begin{align}
    \frac{|a_r|}{r}+|a_{rr}|
    &\leq C\frac{\epsilon W}{1+r^2},
    \label{ar_bound}\\
    \frac{|b_r|}{r}+|b_{rr}|
    &\leq C\frac{\epsilon}{1+r^2}.
    \label{br_bound}
\end{align}

We next estimate the derivatives involving $z$. Since $|tP'(t)|\leq C$ for all $t>0$ and $|z|\leq v$, we have
\begin{align}
    |a_z|
    &\leq\frac{\epsilon|z|}{v^2}
    \left(|uP'(u)|+|vP'(v)|\right)\notag \leq C\frac{\epsilon}{v}.
    \label{az_bound}
\end{align}

For $b_z$, Since
\[
    \frac{ru}{v}=\frac{r}{\sqrt{1+r^2}}\leq 1,
    \qquad
    \frac{|z|}{v}\leq 1,
    \qquad
    0\leq q\leq 1,
\]
the second and third expressions for $b_z$ give, respectively,
\[
\begin{aligned}
    \frac{|b_z|}{r}
    &=\frac{\epsilon}{1+r^2}
    \frac{ru}{v}\frac{|z|}{v}|B'(u)|
    \leq\frac{C\epsilon W}{1+r^2},\\
    \frac{|b_z|}{v}
    &=\frac{\epsilon}{1+r^2}
    q\frac{|z|}{v}\frac{|B'(u)|}{u}
    \leq\frac{C\epsilon W}{1+r^2}.
\end{aligned}
\]

For $b_{rz}$, Since
\[
    r|u_z|
    =\frac{ru}{v}\frac{|z|}{v}
    \leq 1,
\]
we have
\[
\begin{aligned}
    |b_{rz}|
    &=\frac{\epsilon r|u_z|}{1+r^2}
    \left|(2-3q)B'(u)-quB''(u)\right|\\
    &\leq\frac{C\epsilon}{1+r^2}
    \left(|B'(u)|+|uB''(u)|\right)
    \leq\frac{C\epsilon W}{1+r^2}.
\end{aligned}
\]

In summary, the preceding estimates give
\begin{equation}\label{derivative_estimates}
    \begin{aligned}
        |a_{rr}|+\frac{|a_r|}{r}
        +|b_{rz}|+\frac{|b_z|}{r}+\frac{|b_z|}{v}
        &\leq C\frac{\epsilon W}{1+r^2},\\
        |a_{rr}|+|b_{rr}|+\frac{|b_r|}{r}
        &\leq C\frac{\epsilon}{1+r^2}.
    \end{aligned}
\end{equation}
It is also easy to see
\[
    r|a_r|+r|b_r|+v|a_z|\leq C\epsilon.
\]
consequently,
\begin{align}
    &|a_rb_r|+|a_zb_z|+|a_rb_z|\notag\\
    &\qquad=
    r|b_r|\frac{|a_r|}{r}
    +v|a_z|\frac{|b_z|}{v}
    +r|a_r|\frac{|b_z|}{r}\notag\\
    &\qquad\leq
    C\epsilon\left(
        \frac{|a_r|}{r}
        +\frac{|b_z|}{v}
        +\frac{|b_z|}{r}
    \right)\notag\\
    &\qquad\leq C\frac{\epsilon^2W}{1+r^2}.
    \label{product_estimates}
\end{align}

\medskip
\noindent
\textit{Step 3. Verification of the three inequalities.}

We now apply \eqref{derivative_estimates} and
\eqref{product_estimates} to complete the proof.

First, since $w\leq1/r$ and $W\leq1$, we have
\begin{align*}
    |a_{rr}|+|b_{rr}+2wb_r|
    &\leq |a_{rr}|+|b_{rr}|+2\frac{|b_r|}{r}\\
    &\leq C\frac{\epsilon}{1+r^2}\\
    &\leq C\epsilon\kappa.
\end{align*}

Second, using $0\leq a+b\leq9\epsilon$, we obtain
\begin{align*}
    &(a+b)|a_{rr}+wa_r|+|a_rb_r|+2|a_zb_z|\\
    &\qquad\leq
    9\epsilon\left(|a_{rr}|+\frac{|a_r|}{r}\right)
    +|a_rb_r|+2|a_zb_z|\\
    &\qquad\leq C\frac{\epsilon^2W}{1+r^2}\\
    &\qquad\leq C\epsilon L.
\end{align*}

Finally, since $W^2\leq W$, we have
\begin{align*}
    &\left(|b_{rz}+wb_z|+|a_rb_z|\right)^2\\
    &\qquad\leq
    \left(
        |b_{rz}|+\frac{|b_z|}{r}+|a_rb_z|
    \right)^2\\
    &\qquad\leq C\frac{\epsilon^2W^2}{(1+r^2)^2}\\
    &\qquad\leq C\frac{\epsilon^2W}{(1+r^2)^2}\\
    &\qquad\leq C\epsilon\kappa L.
\end{align*}

Taking $C$ to be a common constant in the preceding
three estimates and choosing $\epsilon>0$ sufficiently
small so that
\[
    \epsilon\leq\frac1{16},
    \qquad C\epsilon\leq\frac1{64},
\]
we obtain \eqref{radial_inequality}, \eqref{axial_inequality} and \eqref{mixed_inequality}. These are \eqref{transverse_control}, \eqref{axial_error_control} and \eqref{mixed_control} and thus all conditions in section \ref{nonproper_conditions} and Theorem \ref{Ricci} are satisfied.

\bibliographystyle{plainurl} % 或 alphaurl、abbrvurl、unsrturl

\bibliography{references}
\end{document}